\documentclass[11pt,a4paper]{amsart}
\usepackage{amsmath,amssymb,booktabs}
\usepackage[margin=1.08in]{geometry}
\usepackage[hidelinks]{hyperref}
\hypersetup{pdftitle={Euler Lie algebras of section rings and their Hom twists},
  pdfauthor={Geoffrey Mboya}}
\newtheorem{theorem}{Theorem}[section]
\newtheorem*{theorem*}{Theorem}
\newtheorem{proposition}[theorem]{Proposition}
\newtheorem{corollary}[theorem]{Corollary}
\theoremstyle{definition}
\newtheorem{example}[theorem]{Example}

\newcommand{\PP}{\mathbb P}
\newcommand{\CC}{\mathbb C}
\newcommand{\OO}{\mathcal O}
\title[Euler Lie algebras of section rings]{Euler Lie algebras of section rings and their Hom twists}
\author{Geoffrey Mboya}
\address{Department of Mathematics, Maseno University, Kenya}

\begin{document}

\begin{abstract}
Let $W(R)$ be the Lie algebra of multiples of the Euler derivation of a connected commutative graded domain over $\CC$ with primitive nonnegative grading. We recover $R$ from $W(R)$ and classify Lie
embeddings by graded embeddings into Veronese rings. Regular Hom--Lie twists retain graded automorphisms, and a diagonal twist recovers multidegrees and finite-order symmetries. Finitely many brackets recover homogeneous equations of bounded degree.

For a hypersurface in a split scroll, quadrics recover the embedded scroll and the first further relations recover the hypersurface.
For the Gross--Ruan threefolds, the determinantal row classes give a weighted sextic and a weighted octic. We compute section characters
on the aligned rays. On the ample rays $aL+A_i$ with $a\ge2$ the
characters agree in every degree, while the quadratic kernels
distinguish the two scrolls and quartics recover the threefolds.
\end{abstract}


\maketitle

\section{Introduction}

\noindent
Gross constructed two diffeomorphic Calabi--Yau threefolds
as smoothings of a common singular threefold
\cite[Theorem~2.2]{Gross}. Ruan distinguished their symplectic
deformation types by a Gromov--Witten invariant
\cite[Theorem~A.4.3]{Ruan}, and Thomas distinguished them by the
holomorphic Casson invariant \cite[Section~4]{Thomas}.
Mboya--Szendr\H{o}i describe the threefolds as anticanonical
hypersurfaces in $\mathbb F(0,1,1,2)$ and $\PP^1\times\PP^3$
and give determinantal models whose row factors select
the classes $A_0=M-L$ and $A_1=M$ \cite[Section~3.2]{MS}.

\noindent
We ask what section multiplication detects on corresponding
divisor classes. The complete rings of the row classes give
a weighted sextic and a weighted octic. On the ample rays
$aL+A_i$ with $a\ge2$, the dimensions and the traces of the
coordinate involution agree in every degree. The quadratic
relations nevertheless recover scrolls of types
$(a-1,a,a,a+1)$ and $(a,a,a,a)$, and the first further
relations are quartic (Theorem~\ref{thm:equal-series}).

\noindent
The graded-ring method uses section counts to guide the choice
of generators and equations \cite{Reid,ABR,CR}. To recover the
equations from a bracket, let $R$ be a section ring with Euler
derivation $E_R$. The Lie algebra $W(R)=R E_R$ records products
by $[fE_R,hE_R]=(n-m)fhE_R$ for $f\in R_m$ and $h\in R_n$.
Its abstract bracket recovers the grading and also determines
products in equal degrees.

\begin{theorem*}[Euler correspondence]
Let $R,S$ be commutative graded domains over $\CC$ with
degree-zero part $\CC$ and primitive nonnegative grading:
the positive degrees in the support have greatest common
divisor one.
\begin{enumerate}
\item The Euler line in $W(R)$ is intrinsic. Its normalized
Euler element and its bracket recover the graded ring $R$.
\item Injective Lie maps $W(R)\to W(S)$ correspond to
graded ring embeddings $R\to S^{(d)}$, where $d\ge1$ and
$S^{(d)}$ is the $d$th Veronese with its regraded grading.
\item The regular multiplicative Hom--Lie algebras with
untwist of this form correspond to graded domains equipped
with graded automorphisms. The maps are the equivariant
Veronese embeddings.
\end{enumerate}
\end{theorem*}

\noindent
The proofs in Section~\ref{sec:dictionary} recover the grading
from the adjoint action and the missing products by cancellation.
They also give bounds for recovering equations, an isomorphism
functor in families, and a multigraded version that recovers the
ray rings and a finite-order symmetry. The multigraded construction
applies to spaces of degree-four stable maps
(Corollary~\ref{cor:kontsevich}).

\noindent
For a hypersurface of class $rH-\ell L$ in a split scroll over
$\PP^1$, with $r\ge3$ and $\ell\ge0$, the quadratic ideal is
that of the scroll. The first additional equations are the
relative equation multiplied by the binary forms of degree
$\ell$. They generate the ideal modulo the scroll quadrics
(Theorem~\ref{thm:scroll-general}).

\section*{Acknowledgements}
This research was supported by the UNESCO-TWAS Seed Grant for New
African Principal Investigators (SG-NAPI), Agreement No.~3240349759.

\section{The Euler correspondence}\label{sec:dictionary}

\subsection{Recovering the Euler element}
Throughout this section a graded domain means a commutative
$\CC$-algebra $R=\bigoplus_{m\ge0}R_m$ which is a domain,
with $R_0=\CC$ and primitive grading. This allows
$R_1=0$, for example for $\CC[t^2,t^3]$ with degrees two
and three. We make no finite generation assumption.
Write $E_R(f)=mf$ for $f\in R_m$. This is a derivation,
and $f\mapsto fE_R$ is injective, as is seen by applying
the derivation to any nonzero homogeneous element of
positive degree.
The space $W(R)=R E_R$ is a Lie subalgebra of
$\operatorname{Der}_{\CC}R$. For $f\in R_m$ and $h\in R_n$,
\begin{equation}\label{eq:ordinary-euler}
 [fE_R,hE_R]=(n-m)fhE_R.
\end{equation}
Thus $[E_R,-]$ acts by the degree, and the bracket gives
multiplication between different degrees.

\begin{theorem}\label{thm:intrinsic-euler}
The ordinary Lie algebra $W(R)$ determines $R$ as a
graded algebra. The Euler line is the set of elements
whose adjoint action is locally finite. The Euler element
is the unique generator of that line whose adjoint
eigenvalues are nonnegative integers generating
$\mathbb Z$ as an additive group.
\end{theorem}

\begin{proof}
An endomorphism acts locally finitely if the iterates on each
vector span a finite-dimensional space. The adjoint action
of each scalar multiple of $E_R$ is locally finite because
each vector has finite homogeneous support. Suppose
$D\in W(R)$ has highest nonzero coefficient $f_d$ of
degree $d>0$. Choose $0\ne h\in R_n$ with $n>d$.
In $\operatorname{ad}(D)^j(hE_R)$ the top coefficient is
a nonzero scalar multiple of $f_d^j h$ in degree $n+jd$.
Indeed, each new scalar from \eqref{eq:ordinary-euler}
is $n+\ell d-d$ with $\ell\ge0$. The domain hypothesis
ensures that each leading product is nonzero. The degrees
strictly increase, so the adjoint action is not locally finite.
This gives the intrinsic line. The adjoint eigenvalues
of $E_R$ are exactly the support of $R$. If a scalar
multiple has nonnegative integral eigenvalues, its
scalar is a positive integer, by taking an integral
linear combination of the positive support degrees
equal to one. For its eigenvalues again to generate
$\mathbb Z$, the scalar must equal one.

Every Lie isomorphism now preserves the normalized Euler
element and all its eigenspaces. With the unit corresponding
to $E_R$, \eqref{eq:ordinary-euler} recovers multiplication
in unequal degrees. For two elements $f,h$ of the same
positive degree $m$, choose a nonzero $k$ in degree $3m$,
for example the cube of any nonzero element of degree $m$.
The equation
\[
 (fh)k=f(hk)
\]
has a prescribed right-hand side using unequal-degree
products, and multiplication by $k$ on degree $2m$ is
injective and known from the bracket. It therefore recovers
$fh$ uniquely. This construction commutes with isomorphisms,
and a graded ring isomorphism induces a Lie isomorphism by
\eqref{eq:ordinary-euler}.
\end{proof}

For $R=\CC[x]$, $W(R)$ has basis $x^{m+1}\partial_x$,
$m\ge0$. For related reconstruction results see
\cite{GG,Waterhouse}. If the positive support has greatest common
divisor $g>1$, the bracket recovers the grading divided by $g$.
The original Euler derivation is then $g$ times the normalized one.

The domain hypothesis is used in cancellation. Consider
the two standard graded complete intersections
\[
 \CC[x,y]/(x^2,y^3),\qquad
 \CC[x,y]/(xy,x^3+y^3).
\]
They have the same Hilbert function $(1,2,2,1)$ and
socle in degree three. The map from coefficients to
Euler derivations kills exactly the socle in each, since
its kernel annihilates the positive-degree ideal.
Consequently the Euler Lie algebras have equal homogeneous
dimensions and zero brackets between positive degrees:
the degree-one bracket cancels and the other products
land in degree at least three. The graded rings differ
because their unique quadratic relations have ranks one
and two.

\subsection{Embeddings and Veronese rings}
Write $S^{(d)}=\bigoplus_{m\ge0}S_{dm}$, with $S_{dm}$
placed in degree $m$.

\begin{theorem}\label{thm:embeddings}
Every injective Lie map $W(R)\to W(S)$ is given uniquely by
an integer $d\ge1$ and an injective graded unital map
$\varphi:R\to S^{(d)}$, by the formula
\[
  fE_R\longmapsto d^{-1}\varphi(f)E_S .
\]
Composition multiplies the Veronese indices and composes
the underlying ring maps.
\end{theorem}

\begin{proof}
Let $D$ be the image of $E_R$. There are nonzero eigenvectors
of $\operatorname{ad}(D)$ for every positive $m$ in the
support of $R$, given by the images of those coefficient
spaces. These eigenvalues form an unbounded set.
Write $cE_S$ for the component of $D$ of degree zero. If
$D$ has highest degree $e>0$, then any such eigenvector has
highest degree $e$: a different highest degree $t$ would
give a nonzero component of degree $t+e$ in the bracket
by \eqref{eq:ordinary-euler}. If $v$ is its lowest degree,
comparison in degree $v$ also gives $m=cv$. Since $0\le v\le e$,
this allows only finitely many $m$, a contradiction.
Thus $D=cE_S$. For each positive support degree $m$ of
$R$, the ratio $m/c$ is a positive integer. Taking an
integral linear combination of the support degrees
equal to one gives $1/c=d\in\mathbb Z_{>0}$. The
degree-$m$ space maps into $S_{dm}E_S$.

Rescale the coefficient map by $d$. The bracket shows that
the resulting linear map $\varphi$ preserves unequal-degree
products and has $\varphi(1)=1$. The same cancellation
argument as in Theorem~\ref{thm:intrinsic-euler} gives the
equal-degree products, since the image of the auxiliary
nonzero element is nonzero. Conversely the displayed
formula preserves the bracket, since the degree difference
in $S$ is $d$ times the degree difference in $R$. It is
injective and has the claimed composition rule.
\end{proof}

For a dominant morphism $f:X\to Y$ with
$f^*L_Y\cong L_X^{\otimes d}$, pullback gives such an embedding
of section rings and sends $E_Y$ to $E_X/d$ on the Lie side.

\subsection{Regular Hom--Lie algebras and symmetries}
A regular multiplicative Hom--Lie algebra is a skew bracket
$[-,-]_\alpha$ with an invertible structure map $\alpha$
which preserves the bracket and satisfies
$\sum_{\rm cyc}[\alpha x,[y,z]_\alpha]_\alpha=0$.
If $\sigma$ is a graded automorphism of $R$, its action
on coefficients gives a Lie automorphism $\widehat\sigma$
of $W(R)$. Define
\[
 W(R,\sigma)=(W(R),\widehat\sigma[-,-],\widehat\sigma).
\]
This is Yau's twist \cite{Yau}. Its Hom--Jacobi expression is
$\widehat\sigma^2$ applied to ordinary Jacobi. For the related
construction of Witt-type brackets via $\sigma$-derivations,
see \cite{HLS}.

\begin{theorem}\label{thm:homlie}
Every regular multiplicative Hom--Lie algebra whose
untwisted Lie algebra is isomorphic to some $W(R)$ is
isomorphic to $W(R,\sigma)$ for a graded automorphism
$\sigma$ of $R$. An injective Hom--Lie map
$W(R,\sigma)\to W(S,\tau)$ corresponds precisely to a
Veronese index $d$ and an embedding $\varphi:R\to S^{(d)}$
as in Theorem~\ref{thm:embeddings} satisfying
$\varphi\sigma=\tau\varphi$.
In particular the construction gives an equivalence onto
this subcategory with injective morphisms and identifies
the Hom--Lie automorphism group with the centralizer of
$\sigma$ in $\operatorname{Aut}_{\rm gr}(R)$.
\end{theorem}

\begin{proof}
For a regular Hom--Lie algebra define
$[x,y]=\alpha^{-1}[x,y]_\alpha$. Multiplicativity makes
$\alpha$ an automorphism of this bracket. The twisted
Jacobi expression is $\alpha^2$ applied to the ordinary
Jacobi expression, which proves that the untwist is Lie.
A morphism commutes with both brackets precisely when it
commutes with the untwisted bracket and the structure
maps. On $W(R)$ each ordinary Lie automorphism is induced
by a unique graded ring automorphism by
Theorem~\ref{thm:intrinsic-euler}. The embedding formula
of Theorem~\ref{thm:embeddings} now identifies the
commutation condition with $\varphi\sigma=\tau\varphi$.
Surjectivity of an embedding forces $d=1$, because
the support of $S$ is primitive. This gives the group
statement.
\end{proof}

For the scalar automorphism $\sigma_q(f)=q^mf$ on $R_m$,
the bracket is
\begin{equation}\label{eq:homlie}
 [fE_R,hE_R]_q=q^{m+n}(n-m)fhE_R .
\end{equation}
Primitivity makes scalar twists $q$ and $q'$ compatible along
an embedding of index $d$ exactly when $q=(q')^d$. In particular,
an isomorphism recovers $q$ even at roots of unity. A lift of an
automorphism to a polarization induces a graded automorphism
of the section ring. For an ample line bundle this ring has
primitive grading, and its $\operatorname{Proj}$ recovers the
polarized variety.

\subsection{Recovering equations from finitely many brackets}
In a finite truncation we retain the grading, for example via
the eigenspaces of a scalar twist of infinite order.

\begin{proposition}\label{prop:equation-machine}
Let $x_1,\ldots,x_s$ be homogeneous generators of a graded
domain $R$, of positive degrees at most $w$. Choose $e>w$
with $R_e\ne0$. For any $n>0$, the degree-$n$ equations
of this presentation can be read from the Euler brackets
and the structure map through grade $n+e$. For a ring generated by $R_1$,
this recovers the kernel of
$\operatorname{Sym}^n R_1\to R_n$ through grade $n+2$.
\end{proposition}

\begin{proof}
Untwist if necessary. Choose $0\ne k\in R_e$.
For a monomial $x_{i_1}\cdots x_{i_t}$ of degree $n$,
bracket successively with $x_{i_j}E_R$, starting with
$kE_R$. At step $j$ divide by
\[
 e+\sum_{\ell<j}\deg x_{i_\ell}-\deg x_{i_j},
\]
which is positive. Formula \eqref{eq:ordinary-euler}
gives the resulting coefficient
$x_{i_1}\cdots x_{i_t}k$. The operation is independent
of the order after division. Extending linearly to the
weighted degree-$n$ polynomials, its kernel is the
equation space because multiplication by $k$ is injective.
The calculation uses only brackets through grade $n+e$.
When $w=1$ it is defined on the symmetric power of the
entire degree-one eigenspace, using $e=2$, and hence needs
no basis.
\end{proof}

The constructions give the following correspondence.
\[
\begin{array}{@{}ll@{}}
\toprule
\text{Graded rings and geometry}&\text{Euler and Hom--Lie algebras}\\
\midrule
\text{Degree of a section}&\text{Adjoint eigenvalue of the normalized Euler element}\\
\text{Veronese index }d&\text{Euler element maps to }E/d\\
\text{Graded symmetry of the section ring}&\text{Regular structure map }\alpha\\
\text{Homogeneous equation space}&\text{Kernel of a normalized iterated bracket map}\\
\bottomrule
\end{array}
\]

\subsection{An isomorphism functor in families}
\begin{proposition}\label{prop:families}
Let $U$ be a $\CC$-scheme. Suppose the homogeneous pieces
of a sheaf of graded $\OO_U$-algebras $\mathcal R$ are
finite locally free, with degree zero $\OO_U$, and the
geometric fibres are graded domains with nonzero degree
one. Define $W(\mathcal R,\sigma_q)$ by
\eqref{eq:homlie} for a fixed $q$ of infinite order.
Then the graded ring and its Hom--Lie algebra have the
same isomorphism functor, with the comparison compatible
with base change.
\end{proposition}
\begin{proof}
Commutation with $\sigma_q$
makes every Hom--Lie isomorphism graded: distinct weights
differ by invertible constants. The bracket on degree one
normalizes $E$. Unequal-degree products again follow from
the bracket. Locally choose a section $s$ of degree one
nonzero in every fibre. Multiplication by $s^{3m}$ is
injective on the relevant graded pieces because it is
fibrewise injective between finite locally free modules.
The same applies to multiplication by the image of $s^{3m}$
under an isomorphism of the graded coefficient spaces,
since it too is nonzero in every fibre. These maps are
locally split injections, as can be checked by a full-rank
minor. The cancellation proof for equal-degree products
therefore works over any base change, including nonreduced
bases.
\end{proof}

\subsection{Multigradings and rays}

\begin{proposition}\label{prop:multigraded}
Let $B=\bigoplus_{u\in\mathbb Z^t}B_u$ be a commutative domain
over $\CC$, with $B_0=\CC$. Suppose an integral linear functional
$h$ is positive on the nonzero support of $B$ and that the induced
height grading is primitive. Fix distinct primes $p_1,\ldots,p_t$
and put $\chi(u)=\prod_jp_j^{u_j}$. Let $g$ be a finite-order
multigrading-preserving automorphism of $B$. Use the height
Euler derivation and the twist
\[
  \sigma(f)=\chi(u)g(f)\qquad(f\in B_u).
\]
Then $W(B,\sigma)$ determines $B$ with its multigrading and $g$,
up to isomorphism, for the fixed choice of primes.

If $B_v\ne0$ for a nonzero $v$, the restriction of the grading to
$v$ gives a regular Hom--Lie embedding
\[
 W(B(v),\sigma|_{B(v)})\longrightarrow W(B,\sigma),
 \qquad fE_{B(v)}\longmapsto h(v)^{-1}fE_B,
 \qquad B(v)=\bigoplus_{n\ge0}B_{nv},
\]
where $B_{nv}$ has degree $n$ in $B(v)$. Its Veronese index is $h(v)$.
\end{proposition}

\begin{proof}
Theorem~\ref{thm:homlie} recovers the height-graded ring and
its automorphism $\sigma$. On $B_u$ the operator $g$ is
diagonalizable with roots of unity as eigenvalues, since
it has finite order over $\CC$. The eigenvalues of $\sigma$
there have absolute value $\chi(u)$. Distinct multidegrees
give distinct positive rationals, by unique factorization
with integer exponents. Each $B_u$ is therefore the sum of
the eigenspaces of $\sigma$ with this absolute value.
Dividing $\sigma$ by $\chi(u)$ on that sum recovers $g$.
The ray ring has nonzero degree one, so is primitive.
Its inclusion into the height Veronese of index $h(v)$
is graded and intertwines the two actions. The embedding
formula follows from Theorem~\ref{thm:homlie}.
\end{proof}

\begin{corollary}\label{cor:kontsevich}
Let $X=\overline M_{0,0}(\PP^r,4)$ over $\CC$, with $r\ge1$,
and let $D_1,\ldots,D_t$ be independent very ample Cartier classes.
The multisection ring in degrees $\sum_j u_jD_j$ for $u_j\ge0$
is finitely generated. Its height Euler bracket with the prime
twist recovers the multisection ring, all its ray rings, and the
polarized schemes given by their projective spectra.
\end{corollary}

\begin{proof}
Massarenti proves finite generation of the Cox ring of $X$
\cite[Theorem~A]{Massarenti}. Choose homogeneous Cox generators
$z_1,\ldots,z_N$ of degrees $\gamma_i$ in the divisor class group.
Monomials in them of admissible degrees span the multisection
ring. The pairs of exponent vectors $(e,u)$ that satisfy
$e\in\mathbb N^N$, $u\in\mathbb N^t$ and
$\sum_i e_i\gamma_i=\sum_j u_j[D_j]$ form the intersection of the
nonnegative orthant with a subgroup of $\mathbb Z^{N+t}$.
In the real span of this subgroup the orthant gives a rational
polyhedral cone, and the subgroup is a full lattice in its
span. Gordan's lemma gives finite generation of the monoid,
including when the divisor class group has torsion. The
images of its monomial generators generate the multisection ring.
Since $X$ is integral, products of nonzero sections are nonzero.
The sum of the coordinates gives a primitive height because
very ample line bundles have sections in each coordinate degree.
Apply Proposition~\ref{prop:multigraded} with $g=1$. Every
nonzero ray considered here is ample, so its recovered section
ring has projective spectrum $X$ with the ray polarization.
\end{proof}

If a ray presentation has generator weights at most $w$ and
relations generated in degrees at most $b$, an anchor in degree
$e>w$ recovers its defining ideal from brackets through degree
$b+e$ by Proposition~\ref{prop:equation-machine}.

\section{Recovering equations on split scrolls}\label{sec:scrollframework}

Let $V=\bigoplus_{j=1}^{s+1}\OO_{\PP^1}(d_j)$ with
$s\ge2$ and $d_j\ge0$. Write $H$ for the tautological
class on the scroll $\mathcal F$ and $L$ for the pullback
of the class of a point, with the convention
$\pi_*\OO_{\mathcal F}(H)=V$. Write $S(d_1,\ldots,d_{s+1})$
for the image of the morphism given by $H$.
If all $d_j>0$, the morphism embeds $\mathcal F$ as a
rational normal scroll.

\begin{theorem}\label{thm:scroll-general}
Let $Y\subset\mathcal F$ be an integral hypersurface defined
by a section $F$ of $rH-\ell L$ with $r\ge3$ and $\ell\ge0$.
Assume $\sum_j d_j>0$. Its section ring for $H|_Y$ is
generated in degree one. Its ideal in the polynomial ring
on that space of sections is generated by the scroll
quadrics and by $\ell+1$ minimal equations of degree $r$
modulo the scroll ideal. On $\mathcal F$ the latter
equations restrict to
\[
 F\,S^\ell(t_1,t_2).
\]
For all $d_j>0$, degrees through two of the section ring
recover the embedded scroll and its splitting type.
Degrees through $r$ recover $Y$ as an embedded scheme.
The corresponding Euler brackets through degrees four and
$r+2$, respectively, suffice when their grading is given.
\end{theorem}

\begin{proof}
For the ambient scroll, the monomials of degree one
are $z_{j,k}=y_jt_1^{d_j-k}t_2^k$ for $0\le k\le d_j$,
where $y_j$ is the fibre coordinate for the $j$th summand.
Products span the degree-$n$ sections, because multiplication
of binary forms of nonnegative degrees is surjective.
The kernel of the map from the polynomial ring is generated
by the minors of the two-row matrix whose columns in the
$j$th block are $(z_{j,k},z_{j,k+1})^{\mathsf t}$ for
$0\le k<d_j$ \cite{KPU}. To see this directly, two monomials
have the same image if their numbers of factors from each
block agree and their index sums agree. Pair the factors
block by block. A minor transfers one index unit from
a factor above its paired index to one below its paired
index. If the two variables merely exchange, exchange their
pairing. This reduces the sum of the index differences in
absolute value by two. The minors thus generate all
binomial relations, which span the kernel by independence
of the image monomials.

In the hypersurface restriction sequence the left term
in degree $n$ is $(n-r)H+\ell L$. If $n<r$, both its
$H^0$ and $H^1$ vanish by fibre cohomology on $\PP^s$
and the Leray spectral sequence. If $n\ge r$, its
pushforward is a sum of line bundles of degrees
$\ell+\sum_j v_jd_j$ for $\sum_jv_j=n-r$, and it has
no $H^1$. Thus restriction onto $Y$ is surjective and
is an isomorphism in degrees below $r$. Its kernel
starts in degree $r$ at the indicated $\ell+1$ sections.
Multiplication of binary forms, separately for each fibre
monomial, shows that these generate the kernel in every
higher degree. The scroll quadrics generate the ambient
ideal, so the additional equations are minimal and have
degree $r$.

When every summand is positive, the quadrics give the
smooth embedded scroll. Every linear $\PP^s$ on it is a
ruling fibre. Indeed, any nonconstant map $\PP^s\to\PP^1$
would be given by a base-point-free pencil of positive-degree
hypersurfaces, which is impossible for $s\ge2$. Hence
a projective equivalence of such scrolls descends to an
automorphism of the base, using local sections of the
projective bundles to descend. The pushforward of the
hyperplane bundle then determines the splitting type.
In degree $r$, the restrictions of the additional equations
generate the ideal sheaf of $Y$ on the scroll, since $S^\ell$
is base-point-free. This determines the embedded hypersurface
scheme and its equation up to scalar once the scroll
coordinates are fixed. The bracket bounds follow from
Proposition~\ref{prop:equation-machine}.
\end{proof}

\begin{example}
On $\PP^1\times\PP^2$, take $H$ of bidegree $(1,1)$ and a
smooth hypersurface $Y$ of bidegree $(2,3)$, an anticanonical
K3 surface. Here the splitting is $(1,1,1)$ and
$(r,\ell)=(3,1)$. The quadratic relations recover the
Segre threefold in $\PP^5$. Modulo its quadrics, the
two cubic relations are the restrictions $t_1F,t_2F$.
Their common zero scheme on the Segre threefold is $Y$.
The graded Euler brackets through grade five thus determine
the embedded K3 surface.
\end{example}

\section{The Gross--Ruan pair and its row rings}\label{sec:scrolls}
Use the coordinates $(t_1,t_2;x_1,x_2,x_3,x_4)$ of
\cite[Section~2]{MS}. Write $L$ for the class of $t_i=0$ and $M$
for the class of $x_1=0$. On $\mathcal F_0$ the classes of
$x_2,x_3,x_4$ are $M-L,M-L,M-2L$. On $\mathcal F_1$ all the
$x_j$ have class $M$. The hypersurface classes are $4M-2L$
and $4M+2L$, respectively. The projection to $[t_1:t_2]$ restricts to the K3 fibration
$f:X_i\to\PP^1$. We use the same symbols for the indicated
line bundles on the scroll and on its hypersurface. In the notation of
\cite{MS}, $L_{d,e}$ denotes $dL+eM$. In particular the row
classes are $L_{-1,1}$ on $X_0$ and $L_{0,1}$ on $X_1$.
A monomial $x^q=x_1^{q_1}\cdots x_4^{q_4}$ of fibre degree
four has a base coefficient of degree $q_2+q_3+2q_4-2$ on
$\mathcal F_0$, and of degree two on $\mathcal F_1$.
A negative coefficient degree means that the monomial is absent.

\subsection{The two determinantal matrices}
Write $S^d(t_1,t_2)$ for the binary forms of degree $d$, with
$S^d=0$ for $d<0$. In the notation of \cite[Section~3.2]{MS}, the
half-anticanonical classes of the scrolls are $2M-L$ and $2M+L$.
The pullbacks of the coordinate entries of $M_0$ and $M_1$ have
the factorizations
\[
\begin{aligned}
 M_0={}&
 (x_2,x_3,t_1x_4,t_2x_4)^{\mathsf t}
 (x_1,t_1x_2,t_1x_3,t_2x_2,t_2x_3,t_1^2x_4,t_1t_2x_4,t_2^2x_4),\\
 M_1={}&
 (x_1,x_2,x_3,x_4)^{\mathsf t}
 (t_1x_1,t_1x_2,t_1x_3,t_1x_4,t_2x_1,t_2x_2,t_2x_3,t_2x_4).
\end{aligned}
\]
The first list of factors on each line will be denoted by $s$.
The second lists are bases of $H^0(\mathcal F_0,\OO(M))$ and
$H^0(\mathcal F_1,\OO(M+L))$, respectively. For instance
the coefficient of $x_j$ in the first of these spaces lies in
$S^{d_j}(t_1,t_2)$ for $(d_1,d_2,d_3,d_4)=(0,1,1,2)$.
The entries of $M_0$ are the pullbacks
$y_{abij}=t_1^at_2^bx_ix_j$ with $a+b=d_i+d_j-1$.
Each admissible monomial occurs: a pair containing $x_2$ or
$x_3$ has such a row factor, and a pair containing $x_4$ but
neither $x_2$ nor $x_3$ has a base factor which can be put
with $x_4$. The entries of $M_1$ are the pullbacks
$z_{abij}=t_1^at_2^bx_ix_j$ with $a+b=1$.
Thus both matrices give the complete half-anticanonical systems.
On $\mathcal F_0$ the base locus is the section
$B=\{x_2=x_3=x_4=0\}$, and on $\mathcal F_1$ the system is free.
In \cite[Theorem~10]{MS}, $N$ is a $4\times9$ matrix whose
entries are linear in the projective coordinates, with coefficients
depending on the deformation parameter.
Its minors interpolate between the two ambient rank-one models.
The factorization on the original scrolls is what singles out
the classes $A_i$ used here.

Write $f_0=0$ for an equation of $X_0$. Near $B$ the term of
$f_0$ linear in the normal coordinates is $cx_1^3x_4$ with
$c\in\CC$. Indeed $x_1^4$ and $x_1^3x_j$ for $j=2,3$ have
negative coefficient degree. We assume $c\ne0$, as holds
for general $X_0$. On $x_1\ne0$ the implicit function theorem,
or Nakayama's lemma for the ideal of $B$, shows that $x_2,x_3$
in local frames generate that ideal on $X_0$ and that
$x_4$ vanishes to order at least two along $B$. The normal
bundle is consequently $\OO_B(-1)^{\oplus2}$, since
$A_0|_B=\OO_B(-1)$. In particular $H^0(B,N_{B/X_0})=0$.
The same coefficient $c$ will be the leading coefficient
of the weighted sextic equation.

\section{Cox subalgebras and Hom--Lie brackets}\label{sec:rings}
\subsection{The row section rings}
The section spaces of classes $aL+bM$ with their usual
multiplication form the corresponding divisor-graded part of
the Cox ring \cite{Cox}. We work on the ray generated by the row
class, using the complete section ring
$R_i=\bigoplus_{m\ge0}H^0(X_i,\OO_{X_i}(mA_i))$.
In particular, the definition allows generators outside the
subalgebra generated by the rows.

\begin{theorem}\label{thm:presentations}
The four row sections are a basis in degree one. The minimal
presentations of the two graded rings are
\begin{align}
 R_0&=\CC[x_2,x_3,u,v,w]/(F_0),
 &u=t_1x_4,\quad v=t_2x_4,\quad w=x_1x_4,\quad \deg w=2,
 \label{eq:r0}\\
 R_1&=\CC[x_1,x_2,x_3,x_4,w]/(F_1),
 &F_1=w^2-p_1^2+4p_0p_2,\quad \deg w=4 .
 \label{eq:r1}
\end{align}
Here the four row variables have degree one. The $p_i$ are
quartics, and $F_0$ is a weighted sextic specified in the proof.
After multiplying $F_0$ by a nonzero constant, both relations
are monic in $w$. The Hilbert series are
\[
 H_{R_0}(z)=\frac{1+z^2+z^4}{(1-z)^4},
 \qquad H_{R_1}(z)=\frac{1+z^4}{(1-z)^4}.
\]
Consequently $\operatorname{Proj}R_0$ and
$\operatorname{Proj}R_1$ are a sextic in $\PP(1,1,1,1,2)$
and an octic in $\PP(1,1,1,1,4)$, respectively.
\end{theorem}

\begin{proof}

\smallskip\noindent\textit{The special scroll.}\enspace
Using the equation $f_0=0$ of $X_0$, set
\[
 F_0=x_4^2 f_0(u/x_4,v/x_4;\,w/x_4,x_2,x_3,x_4).
\]
To see why this is a polynomial, write a term of $f_0$ as
$\beta_\nu(t_1,t_2)x^\nu$, with base coefficient degree
$k=\nu_2+\nu_3+2\nu_4-2$. After substitution, the exponent of $x_4$
is $2-k-\nu_1+\nu_4=0$, since $\sum \nu_j=4$. The term becomes
$\beta_\nu(u,v)w^{\nu_1}x_2^{\nu_2}x_3^{\nu_3}$, of weight
$k+2\nu_1+\nu_2+\nu_3=6$. The term $cx_1^3x_4$ from the
normal derivative along $B$ gives $cw^3$. Thus the local
smoothness calculation also supplies the leading coefficient
of the cubic relation in $w$.
To check injectivity, put
$P_0=\CC[x_2,x_3,u,v,w]/(F_0)$. The coefficient $c$ of $w^3$
is nonzero, so $P_0$ is free over $\CC[x_2,x_3,u,v]$ with
basis $1,w,w^2$. In particular it injects into $P_0[u^{-1}]$.
On the chart $t_1x_4\ne0$ of the scroll there is a unique
Cox-torus representative with $t_1=x_4=1$. The four remaining
coordinates, expressed as functions on the chart, are
$x_2/u,x_3/u,v/u,w/u^2$. The equation on the chart of $X_0$
is $F_0/u^6=0$ in these functions. Hence the degree-zero
part of $P_0[u^{-1}]$ is precisely the coordinate ring of that
chart of $X_0$. Since $u$ is invertible of degree one, each
degree on this localization is the degree-zero part times
a power of $u$. This proves that $P_0\to R_0$ is injective.

For $n\ge1$, Theorem~\ref{prop:ray-count} gives
$h^0(X_0,\OO(nA_0))=(n^3+7n)/2$. These dimensions agree
with those of $P_0$: in degree $n$ its free basis gives
$\binom{n+3}{3}_{+}+\binom{n+1}{3}_{+}+\binom{n-1}{3}_{+}$.
They also agree in degree zero. The injection is therefore
an isomorphism.

\smallskip\noindent\textit{The product scroll.}\enspace
Write the equation of $X_1$ as
$f_1=t_1^2p_0+t_1t_2p_1+t_2^2p_2=0$. The two expressions
\[
 w=2p_0t_1/t_2+p_1 \quad(t_2\ne0),\qquad
 w=-2p_2t_2/t_1-p_1 \quad(t_1\ne0)
\]
agree by the equation. Squaring gives $w^2=p_1^2-4p_0p_2$.
The two points over a general point of $\PP^3$ have opposite
nonzero values of $w$, giving independence of $1,w$ over the
polynomial ring in the $x_j$. The restriction sequence has
source $\OO(-2,n-4)$ and target $\OO(0,n)$. Thus
$h^0=\binom{n+3}{3}+\binom{n-1}{3}$ for $n\ge0$, where a
binomial term with upper index below three is zero.
These coefficients give the Hilbert series
$(1+z^4)/(1-z)^4$, which is also the Hilbert series of
\eqref{eq:r1}. This proves the presentation. The extra variables are needed: the basis elements involving
$w$ are independent of the row polynomials. The presentations
are minimal because each relation is decomposable in the
homogeneous generators.
\end{proof}

For a calculation of the full Cox ring on the product side
and its variation in families, see \cite{PS}.

The two classes $A_i$ correspond under the usual identification
of the integral divisor lattices \cite[Appendix~A]{Ruan}.
In the bases $(L,M-L)$ on $X_0$ and $(L,M)$ on $X_1$ the
same cubic is $2b^2(6a+b)$ for a divisor with coordinates
$(a,b)$. On $X_1$ this follows from $M^4=0$, $LM^3=1$ on
the scroll and $[X_1]=2L+4M$. The double factor of the cubic
forces an integral automorphism to send $b$ to $b$ or $-b$
and to fix $6a+b$. The second choice would send $a$ to
$a+b/3$, which is not integral on this lattice. Thus the cubic
determines the aligned identification on these integral bases.

\subsection{The row brackets}
For either row ring take the scalar automorphism $\sigma_q$
of Theorem~\ref{thm:homlie}. With $w$ the extra generator,
$[E,wE]_q=2q^2 wE$ on $X_0$ and $4q^4 wE$ on $X_1$.
For $q$ of infinite order the eigenspaces of weight $q^2$
have dimensions $11$ and $10$. In either ring the ten
quadratic products of the row sections are independent.
The extra section $x_1x_4$ accounts for the difference.
Theorem~\ref{thm:homlie} also separates these two scalar
twists for every $q\in\CC^\times$, since the ordinary
Lie algebras already recover the two distinct graded rings.

\subsection{A bigraded Cox subalgebra}
Choose the line bundles $L,A_i$ with the Cox linearizations
used above. In the Cox ring take the subalgebra
\[
 S_i=\bigoplus_{a,b\ge0}H^0(X_i,\OO_{X_i}(aL+bA_i)).
\]
In the $(L,M)$ coordinates the summand indexed by $(a,b)$
has bidegree $(a-b,b)$ on $X_0$ and $(a,b)$ on $X_1$.
The ray ring of $aL+bA_i$ is the sum of the pieces
$S_{i,(na,nb)}$ for $n\ge0$, graded by $n$.
For example, $(0,1)$ gives exactly the two rings
in Theorem~\ref{thm:presentations}. The domain property follows
by multiplying sections at the generic point of $X_i$.

\begin{proposition}\label{prop:bigraded-hom}
On $S_i$ let $E$ act in bidegree $(a,b)$ by $a+b$ and
let $\alpha$ act on the coefficient of a multiple of $E$
by $2^a3^b$. Then the Hom--Lie algebra $S_i E$ determines
$S_i$ as a bigraded algebra. When $X_i$ is invariant under
the involution $g$ of Section~\ref{sec:rays}, the choice
$\alpha(fE)=2^a3^b g(f)E$ determines $S_i$ together with
its involution.
\end{proposition}
\begin{proof}
The height $a+b$ grades $S_i$ as in Section~\ref{sec:dictionary};
in particular its degree one contains the base sections.
Apply Proposition~\ref{prop:multigraded} with the primes
$2$ and $3$. In the signed version the signs of the
eigenvalues record the involution on each bidegree.
For example, for $f$ in bidegree $(a,b)$ and $h$ in
bidegree $(c,d)$ the bracket is
\[
 [fE,hE]_\alpha=(c+d-a-b)\alpha(fhE).
\]
Each ray inclusion is an embedding in
Theorem~\ref{thm:embeddings}, with index $a+b$ for
a nonzero pair $(a,b)$. Under the unsigned automorphism
it is equivariant for the scalar ray parameter $2^a3^b$;
under the signed automorphism the ray parameter is
composed with $g$. Thus the single bigraded construction
contains the comparisons on all the rays.
\end{proof}

\section{Section characters on corresponding rays}\label{sec:rays}
Let $g$ act on the Cox coordinates by
\[
 g(t_1,t_2;x_1,x_2,x_3,x_4)=(t_1,t_2;x_1,-x_2,-x_3,x_4).
\]
For the character computation take general invariant equations
on both scrolls, and equip $L,M$ with the coordinate
linearizations. The invariant systems contain $x_j^4$ with
base coefficients that have no common zero whenever the
coefficient degree is nonnegative. They are therefore free
on $\mathcal F_1$ and free away from $B$ on $\mathcal F_0$.
The coefficient of $x_1^3x_4$ is allowed in the invariant system,
so Bertini and the local calculation along $B$ give smooth
general members. The ring presentations and the multiplication
comparisons also apply to general equations without this symmetry.

For a finite-dimensional $g$-representation $V$ write
$\operatorname{ch}_g V=(\dim V,\operatorname{tr}(g\mid V))$.
It determines the two eigenspace dimensions. For the aligned
class $D_i=aL+bA_i$ set
\[
\begin{aligned}
 P(a,b)&=2ab^2+b^3/3+2a+11b/3,&
 E(a,b)&=(1+(-1)^b)(a+b/2),\\
 J(a,b)&=\binom{b-a+1}{3}_{+},&
 T(a,b)&=\begin{cases}
 (b-a)/2& b-a\ge2\text{ and even},\\
 0&\text{otherwise}.
 \end{cases}
\end{aligned}
\]
Here $\binom{u}{3}_{+}$ is zero for $u<3$ and the usual binomial
coefficient otherwise.

\begin{theorem}\label{prop:ray-count}
For $a\ge0$ and $b\ge1$ the cohomology characters are
\[
\begin{array}{c@{\qquad}ccc}
\toprule
 & H^0(D_i) & H^1(D_i) & H^{j\ge2}(D_i)\\
\midrule
X_0 &(P+J,E+T)&(J,T)&(0,0)\\
X_1 &(P,E)&(0,0)&(0,0)\\
\bottomrule
\end{array}
\]
On the ray of $(a,b)$ substitute $(na,nb)$ for $(a,b)$
in grade $n>0$. The characters agree in all grades exactly
when $a\ge b$. For $a<b$ the first difference occurs in the
least positive grade $n$ such that $n(b-a)\ge2$.
\end{theorem}

\begin{proof}
The ambient scrolls satisfy $L^2=0$ and $LM^3=1$.
The relations $M^4=4LM^3$ on $\mathcal F_0$ and
$M^4=0$ on $\mathcal F_1$ give $LA_i^2=4$ and $A_i^3=2$
after restriction. The scroll Euler sequences give the total
Chern class as $(1+L)^2$ times the four factors $1+$ the
fibre coordinate divisor. Adjunction leaves the second Chern
class unchanged under restriction. Expansion gives
$6M^2-4LM$ on $X_0$ and $6M^2+8LM$ on $X_1$, so
$c_2(X_i)\cdot L=24$ and $c_2(X_i)\cdot A_i=44$.
Riemann--Roch gives the common Euler characteristic $P(a,b)$.

The scroll bundles in the hypersurface restriction sequence
have relative degrees $b-4$ and $b$. Their higher relative
cohomology vanishes since $b-4\ge-3$. On $\mathcal F_1$ the
binary coefficient degrees are $a-2$ in the source and $a$
in the target. Hence $X_1$ has no positive cohomology in
these classes. On $\mathcal F_0$ a fibre monomial $x^\nu$
has binary coefficient degree $a+\nu_4-\nu_1-2$ in the
source and $a+\nu_4-\nu_1$ in the target. Multiplication by
$cx_1^3x_4$ pairs the contributing source summands of $H^1$
with exactly the contributing target summands divisible by
$x_4$. For the converse, if such a target summand contributes,
then $\nu_1\ge a+\nu_4+2\ge3$, and division by $x_1^3x_4$
preserves its coefficient degree and sign. Projecting onto
these target summands gives a triangular isomorphism, since
the other terms of the equation strictly lower the $x_1$
exponent relative to the leading identification. Thus only
the target summands with $\nu_4=0$ contribute to the cokernel.

For $\nu_1=j\ge a+2$ the remaining terms have multiplicity
$(j-a-1)(b-j+1)$ and sign $(-1)^{b-j}$.
In the variable $t$ recording $b-a-2$, the ordinary and
signed generating functions for these sums are respectively
$(1-t)^{-4}$ and $(1-t)^{-2}(1+t)^{-2}$.
Indeed, writing $r=j-a-2$ and $s=b-j$ gives the two factors
$r+1$ and $s+1$, with sign $(-1)^s$. This gives $J$ and
$T$. There is no cohomology above degree one because the
base is a curve and the higher direct images vanish.

It remains to compute the equivariant Euler characteristic.
The fixed locus in either scroll consists of the two ruled
surfaces with fibre coordinates of one sign. On $\mathcal F_1$
the two fixed curves are of bidegree $(2,4)$ in
$\PP^1\times\PP^1$. On $\mathcal F_0$ the negative surface
has the same bidegree $(2,4)$ after using $M-L$ as its fibre
class. The positive surface is $\mathbb F(0,2)$, and the
equation there is $x_4$ times a section of $3M$.
Its fixed curves are $B$ and the residual curve of class $3M$,
disjoint from $B$ because $c\ne0$. The restricted systems on
the $(2,4)$ surfaces are complete, and on the residual
surface the system $|3M|$ is base-point-free. The general
fixed curves are smooth. Their degrees against $(L,A_i)$ are
$(4,2)$ on each $(2,4)$ curve and $(1,-1),(3,3)$ on the two
positive curves on $X_0$. For the last pair, use $LM=1$ and
$M^2=2$ on $\mathbb F(0,2)$.

For completeness, in the holomorphic fixed-point formula
\cite{AB}, a fixed curve $C$ has both normal signs $-1$.
If $n_1,n_2$ are the normal Chern roots, the degree-zero
term of the inverse denominator is $1/4$ and its
degree-one term is $(n_1+n_2)/8$. The latter combines with
the degree-one Todd term to give
$c_1(T_{X_i}|_C)/8=0$. A curve on which the line bundle has
sign $\epsilon$ therefore contributes
$\epsilon\deg(D_i|_C)/4$. The fibre of $L$ has sign $+1$.
The sign of $A_i$ is the sign of a nonzero coordinate
along the fixed fibre, so $D_i$ has sign $1$ on the positive
curves and $(-1)^b$ on the negative curves. On each
threefold the positive and negative degree totals are both
$4a+2b$. The equivariant Euler characteristic is consequently
$E(a,b)$. Adding the degree-one cohomology character
finishes the computation.
\end{proof}

\subsection{Three sample rays}
In the following table each pair gives dimension and trace.
The last row records the excess cohomology on the ray
$(1,2)$ explicitly.
\[
\begin{array}{cc@{\qquad}cc@{\qquad}c}
\toprule
(a,b)&n&H^0(X_0,nD_0)&H^0(X_1,nD_1)&H^1(X_0,nD_0)\\
\midrule
(0,1)&1&(4,0)&(4,0)&(0,0)\\
(0,1)&2&(11,3)&(10,2)&(1,1)\\
(2,1)&1&(12,0)&(12,0)&(0,0)\\
(2,1)&2&(50,10)&(50,10)&(0,0)\\
(1,2)&1&(20,4)&(20,4)&(0,0)\\
(1,2)&2&(105,9)&(104,8)&(1,1)\\
\bottomrule
\end{array}
\]
For $(1,2)$ in grade two the surviving scroll summand is
$x_1^4$ with binary coefficient bundle $\OO_{\PP^1}(-2)$.
Its $H^1$ is one-dimensional of positive sign. The two
Euler characteristics are both $104$, with trace $8$.
On the entire ray $(1,2)$ the differences of the Hilbert
and trace series are respectively $z^2/(1-z)^4$ and
$z^2/(1-z^2)^2$, by the formulas for $J$ and $T$.

\section{Quadrics and quartics on the Gross--Ruan rays}

\begin{theorem}\label{thm:equal-series}
For $a\ge1$ put $D_i=aL+A_i$ and let $T_i=R(X_i,D_i)$.
The section characters of $T_0$ and $T_1$ agree in every
degree. Their degree-two truncations are nonisomorphic.
The kernels of quadratic multiplication define the
scroll models
\[
 S(a-1,a,a,a+1),\qquad S(a,a,a,a)
\]
in $\PP^{4a+3}$. Modulo the scroll quadrics, the ring $T_i$
has $4a-1$ minimal quartic equations, restricting on the
scroll to $f_i S^{4a-2}(t_1,t_2)$. The bracket through
grade four determines the ambient models, and for
$a\ge2$ the bracket through grade six determines the
embedded threefolds, with the grading supplied as in
Proposition~\ref{prop:equation-machine}.
\end{theorem}

\begin{proof}
The equality of characters follows from
Theorem~\ref{prop:ray-count}. On $\mathcal F_0$ the class
$D_0=M+(a-1)L$ gives the indicated splitting type, and on
$\mathcal F_1$ the class $D_1=M+aL$ gives the balanced
type. In both cases $[X_i]=2L+4A_i=4D_i-(4a-2)L$.
Thus Theorem~\ref{thm:scroll-general} gives the ideals
and the bracket bounds. For $a\ge2$ the differing
splittings distinguish the projective scrolls by that
theorem. For $a=1$, the coordinate of the degree-zero
summand occurs in none of the minors. Its point is the
vertex of the cone over $S(1,1,2)$. In the affine chart at
the vertex all equations have vanishing linear terms,
so the vertex is singular. The balanced $S(1,1,1,1)$
is smooth. In each case the projective models are
therefore inequivalent. An isomorphism through degree two
would identify their quadratic kernels by a linear change
of degree-one coordinates. The degree-one spaces alone
are isomorphic, even as representations of the involution.
This proves that degree two is the first distinguishing
truncation.
\end{proof}

\begin{example}\label{ex:twoone}
On $(a,b)=(2,1)$ the common dimension and trace in
degrees one and two are $(12,0)$ and $(50,10)$. Multiplication
is surjective by Theorem~\ref{thm:equal-series}.
The quadratic kernels therefore both have dimension
$\binom{13}{2}-50=28$. For an involution on a space of
dimension $d$ and trace $t$, the trace on its symmetric square
is $(t^2+d)/2$. The trace on either kernel is consequently
$6-10=-4$. Thus each quadratic relation space has
$12$ positive and $16$ negative directions. The kernels are spanned by the minors of two $2\times8$ scroll matrices.
Writing
$B_j(d)=[(z_{j,k},z_{j,k+1})^{\mathsf t}]_{k=0}^{d-1}$,
the blocks are
\[
 [B_1(1)\mid B_2(2)\mid B_3(2)\mid B_4(3)]
 \quad\text{and}\quad
 [B_1(2)\mid B_2(2)\mid B_3(2)\mid B_4(2)].
\]
Their zero schemes are $S(1,2,2,3)$ and $S(2,2,2,2)$
in $\PP^{11}$. In degree four each needs seven further
equations after imposing the scroll quadrics, obtained
by multiplying its hypersurface equation by
$t_1^6,t_1^5t_2,\ldots,t_2^6$.
\end{example}

\section{The graded-ring comparison}

The graded-ring method uses Hilbert data to guide the choice of
weights and equations \cite{Reid}. Alt\i nok--Brown--Reid compute
Hilbert series using the basket of singularities \cite{ABR}.
Corti--Reid obtain weighted projective formats from equations of
weighted homogeneous spaces \cite{CR}. Here the varieties are
fixed and the polarization varies. On the row ray, ordinary
Riemann--Roch and $H^1$ give the Hilbert series, while the normal
derivative along $B$ and the quadratic discriminant give the
equations. On $(1,2)$ the surviving $H^1$ separates the section
characters despite equality of the equivariant Euler characteristics.

The extra weight-two generator has a counterpart in the
half-anticanonical model of \cite[Remark~9]{MS}.

\begin{proposition}\label{prop:half}
Let $H=2M-L$ on $\mathcal F_0$. The complete $H$-section ring
is generated by its degree-one monomials and by $x_1^3x_4$
of degree two. The latter spans the quotient of the
degree-two piece by products of degree-one elements.
Under the substitution defining the weighted sextic in
Theorem~\ref{thm:presentations}, this monomial contributes
$cw^3$ to the relation.
\end{proposition}
\begin{proof}
A monomial of grade $n$ has fibre degree $2n$. Let $r$ be
the number of its factors from $x_2,x_3,x_4$, and let $h$
be its $x_4$ exponent. Its base coefficient degree is
$r+h-n$, so $r+h\ge n$. If $r\ge n$, divide the fibre
factors into $n$ pairs, each with at least one factor
different from $x_1$. Each pair has nonnegative base
degree as a section of $H$. Split the binary monomial
among them in those degrees.

If $r<n$, put $j=n-r$. There are at least $j$ factors
$x_4$ because $h\ge j$. Also $r\ge n/2$ since $h\le r$,
so there are $2n-r\ge3j$ factors $x_1$. Remove $j$
copies of $x_1^3x_4$. Each has grade two and base degree
zero. The remaining $2r-n$ factors different from $x_1$
can be paired with the remaining $2r-n$ factors $x_1$.
Distribute the binary coefficient among these pairs as
before. This proves generation. In grade two the only
monomial requiring the second case is $x_1^3x_4$,
and it cannot be a product of degree-one sections since
such products vanish at least to order two along $B$.
The substitution sends its term in $f_0$ to $cw^3$.
\end{proof}

Forgetting $x_1^3x_4$ gives the projection to the model defined
by the degree-one monomials in \cite[Remark~9]{MS}. In the row
ring the extra generator is $x_1x_4$ of class $2A_0$, whose cube
gives the leading term of the sextic. On the ample rays, even
the characters of the quadratic kernels can agree
(Example~\ref{ex:twoone}). The kernels as subspaces of the
symmetric square recover the different scroll rulings. The
iterated bracket maps distinguish the rings through these kernels.

\section*{AI Disclosure}
I used OpenAI Codex to revise the exposition, check references,
develop the multigraded reconstruction and stable-map application,
and test the ray character formulas against direct scroll sums.
The companion preprint \emph{The Euler Bracket and Proj} reports
the build and axiom audit of eight declarations for the
Codex-assisted Lean~4 scripts. Its scheme-level $\operatorname{Proj}$
identification and the geometric results here have written proofs.
I take responsibility for the statements, proofs, and final text.

\end{document}